\documentclass[10pt,a4paper,leqno]{article}
\usepackage[TS1,T1]{fontenc}
\usepackage{textcomp}
\usepackage{lmodern}
\input{ts1lmr.fd}
\usepackage{amsmath,amssymb,amsthm,mathtools}
\usepackage{enumitem,float,needspace}
\usepackage[margin=3cm]{geometry}
\usepackage{titlesec,fancyhdr}
\usepackage[hidelinks]{hyperref}
\titleformat{\subsection}{\normalfont\itshape}{\thesubsection.\enspace}{1pt}{}
\numberwithin{equation}{section}
\newtheorem{theorem}{Theorem}[section]
\newtheorem{lemma}[theorem]{Lemma}
\newtheorem{proposition}[theorem]{Proposition}

\theoremstyle{remark}
\newtheorem{remark}{Remark}[section]
\newcommand{\R}{\mathbb R}
\newcommand{\dd}{\,\mathrm d}
\newcommand{\proofstep}[1]{\par\smallskip\noindent\textbf{#1}\par\nobreak}
\allowdisplaybreaks[2]
\title{A Complete Characterization of Wave Breaking
for the Camassa--Holm Equation}
\author{Zhaonan Luo$^{1}$\,\thanks{Email: \texttt{luozhn7@mail.sysu.edu.cn}.},\hspace{0.7em}
Weikui Ye$^{2}$\,\thanks{Email: \texttt{yeweikuisz@szu.edu.cn}.}\hspace{0.7em}and
Zhaoyang Yin$^{1}$\,\thanks{Email: \texttt{mcsyzy@mail.sysu.edu.cn}.}\\[0.7em]
{\small $^{1}$\,School of Science, Shenzhen Campus of Sun Yat-sen University,}\\[-0.2em]
{\small Shenzhen 518107, China}\\[0.2em]
{\small $^{2}$\,School of Mathematical Sciences, Shenzhen University,}\\[-0.2em]
{\small Shenzhen 518060, China}}
\date{}

\begin{document}
\maketitle
\enlargethispage{1pt}
\hrule

\begin{abstract}
A fundamental problem for the Camassa--Holm equation, a model for
nonlinear shallow-water waves, is to determine whether a given initial
profile generates a global strong solution or finite-time wave breaking.
The wave-breaking analysis of Constantin and Escher
\cite{ConstantinEscher1998}, McKean's momentum classification
\cite{McKean2004}, and Brandolese's pointwise criterion
\cite{Brandolese2014} have laid important foundations for its study.
For initial data $u_0\in H^s(\R)$ with $s>3/2$, we first show that
finite-time wave breaking occurs if and only if
$u_x(t_1,x_1)<-|u(t_1,x_1)|$ for some
$(t_1,x_1)\in[0,T^*)\times\R$, where $T^*$ is the maximal existence time.
Numerical experiments show that solutions whose initial profiles fail
this inequality everywhere can satisfy it at a positive time.
Motivated by these observations, we use one-sided weighted quadratic
remainders to establish a sufficient criterion in the same regularity
range that strictly extends Brandolese's pointwise criterion.
Further numerical exploration of initial profiles with nonintegrable
momentum motivates the removal of the $L^1$ assumption.
Specifically, for initial momentum $m_0\in H^s(\R)$ with $s>1/2$, we prove
\[
T^*<\infty
\quad\Longleftrightarrow\quad
\exists\,a<b:\quad m_0(a)>0>m_0(b).
\]
This removes the assumption $m_0\in L^1(\R)$ from McKean's criterion
and provides a complete classification of global existence and
finite-time wave breaking for this class of initial momenta.
\end{abstract}

{\small\noindent\textbf{Keywords:} Camassa--Holm equation; wave breaking;
global existence; momentum characterization.\par}

\tableofcontents

\section{Introduction}

\subsection{The equation and previous results}\label{sec:CH-introduction}

We consider the Camassa--Holm equation on the real line:
\begin{equation}\label{eq:CH}
\begin{cases}
u_t-u_{txx}+3uu_x=2u_xu_{xx}+uu_{xxx},&t>0,\quad x\in\R,\\
u(0,x)=u_0(x),&x\in\R.
\end{cases}
\end{equation}
Set
\[
p(x)=\frac12e^{-|x|},\qquad
P=p*\left(u^2+\frac12u_x^2\right).
\]
Since $(1-\partial_x^2)p=\delta_0$, equation \eqref{eq:CH} has the equivalent nonlocal formulation
\begin{equation}\label{eq:nonlocal}
\begin{cases}
u_t+uu_x=-P_x,\\
P-P_{xx}=u^2+\dfrac12u_x^2,\\
u(0,x)=u_0(x).
\end{cases}
\end{equation}

The integrable hierarchy underlying the CH equation traces back to the
work of Fuchssteiner and Fokas \cite{FuchssteinerFokas1981} on hereditary
symmetries. Camassa and Holm \cite{CamassaHolm1993} derived the equation
as a shallow-water model, exhibited its bi-Hamiltonian structure, and
found peaked solitary waves (peakons). Camassa, Holm, and Hyman
\cite{CamassaHolmHyman1994} developed the Hamiltonian derivation and
studied finite-time wave steepening. Alber, Camassa, Holm, and Marsden
\cite{AlberCamassaHolmMarsden1994} analyzed the geometry of peakons and
constructed multipeakon solutions.
Constantin \cite{ConstantinHamiltonian1997} investigated the Hamiltonian
structure of the equation. Constantin and Strauss \cite{ConstantinStrauss2000}
proved the orbital stability of peakons in $H^1(\R)$. The scattering
problem was studied by Constantin \cite{ConstantinScattering2001}, and
an inverse scattering transform was developed by Constantin, Gerdjikov,
and Ivanov \cite{ConstantinGerdjikovIvanov2006}.

For the Cauchy problem on the line, Li and Olver \cite{LiOlver2000}
established local well-posedness in $H^s(\R)$ for $s>3/2$.
Himonas and Kenig \cite{HimonasKenig2009} showed that the solution map
fails to be uniformly continuous on bounded sets in that range.
Danchin \cite{Danchin2001,Danchin2003} developed the Besov theory,
including the critical space $B^{3/2}_{2,1}(\R)$. Ye, Yin, and Guo
\cite{YeYinGuo2023} obtained local well-posedness in $B^{1+1/p}_{p,1}(\R)$
for $1\le p<\infty$. In the subcritical range $1<s<3/2$, Byers
\cite{Byers2006} used peakon--antipeakon data with small $H^s$ norm to
exhibit arbitrarily short lifespans. Guo, Liu, Molinet, and
Yin \cite{GuoLiuMolinetYin2019} proved norm inflation in $H^{3/2}(\R)$
and more generally in $B^{1+1/p}_{p,r}(\R)$ for $1\le p\le\infty$ and
$1<r\le\infty$. Guo, Ye, and Yin \cite{GuoYeYin2022} proved norm
inflation at the remaining endpoint $B^1_{\infty,1}(\R)$.
At the energy level, Constantin and Molinet \cite{ConstantinMolinet2000}
proved existence and uniqueness of global weak solutions in a class
with nonnegative measure-valued momentum, and Xin and Zhang
\cite{XinZhang2000} obtained global weak solutions for general $H^1(\R)$
data by vanishing viscosity. They also proved conditional weak--strong
uniqueness under additional slope control \cite{XinZhang2002}.
Bressan and Constantin
\cite{BressanConstantin2007Conservative,BressanConstantin2007Dissipative}
constructed global conservative and dissipative continuations.
Conservative uniqueness was proved by Bressan, Chen, and Zhang
\cite{BressanChenZhang2015}. For dissipative weak solutions, Jamr\'oz
\cite{Jamroz2016} proved uniqueness under an Oleinik-type slope bound
and an energy bound in his preprint. Grunert \cite{Grunert2024} gave a
measure-based uniqueness proof for $H^1$ data whose initial slope is
essentially bounded above. Distinct weak continuations for the same
initial data occur after peakon--antipeakon collisions when the choice
of admissibility class is left open \cite{GrunertHolden2016}.
For an energy-conservation criterion under additional spatial
regularity, see Guo and Ye \cite{GuoYe2023}.

All functions are real-valued. We use the notation
\[
\|v\|_{H^1}^2=\int_{\R}(v^2+v_x^2)\dd x,
\qquad H^\infty(\R)=\bigcap_{k=0}^\infty H^k(\R).
\]
For $u_0\in H^s(\R)$, $s>3/2$, the local well-posedness theory yields a unique maximal strong solution
\[
u\in C([0,T^*);H^s(\R))\cap C^1([0,T^*);H^{s-1}(\R)),
\]
where $T^*\in(0,\infty]$. At this regularity, the equation is understood in the form \eqref{eq:nonlocal}. Its $H^1$ energy is conserved, and finite-time breakdown occurs through wave breaking:
\begin{equation}\label{eq:breaking}
\sup_{0\le t<T^*}\|u(t)\|_{L^\infty}\le\frac1{\sqrt2}\|u_0\|_{H^1},
\qquad
\liminf_{t\uparrow T^*}\inf_{x\in\R}u_x(t,x)=-\infty
\quad\text{if }T^*<\infty.
\end{equation}

Constantin and Escher \cite[Theorem~4.1]{ConstantinEscher1998Pisa}
proved wave breaking for odd $H^3(\R)$ data with $u_0'(0)<0$, with
$T^*\le -2/u_0'(0)$. They also proved
\cite[Theorem~4.2]{ConstantinEscher1998} that, for $u_0\in H^3(\R)$,
wave breaking occurs in finite time if
\begin{equation}\label{eq:energycondition}
u_0'(x_0)<-\frac1{\sqrt2}\|u_0\|_{H^1}
\end{equation}
at some $x_0\in\R$. Brandolese \cite[Corollary 2.3]{Brandolese2014} proved that, for $u_0\in H^s(\R)$ with $s>3/2$, finite-time wave breaking occurs if
\begin{equation}\label{eq:pointcondition}
u_0'(x_0)<-|u_0(x_0)|
\end{equation}
at some $x_0\in\R$.

For $H^3(\R)$ data with $T^*<\infty$, Constantin
\cite[Theorem~5.3]{Constantin2000} determined the exact slope blow-up
rate $(T^*-t)\inf_x u_x(t,x)\to-2$. He also identified the breaking
characteristic for a class of sign-changing momenta
\cite[Theorem~5.5]{Constantin2000}. Han and Yang \cite{HanYang2025}
used coupled inequalities for extremal slopes to obtain a sufficient
condition and lifespan estimates. Kim, Kwon, and Yoon
\cite{KimKwonYoon2024} studied the singularity profile and showed that
a class of smooth initial data produces a cusp with sharp spatial
H\"older exponent $3/5$.

Brandolese \cite[Theorem~6.1]{Brandolese2012} obtained a decay criterion
for nonzero $u_0\in H^s(\R)$ with $s>5/2$, assuming
$\liminf_{|x|\to\infty}e^{|x|}(|u_0(x)|+|u_0'(x)|)=0$.
For the periodic Camassa--Holm equation on $\mathbb S^1=\R/\mathbb Z$, Brandolese and Cortez \cite[Theorems~2.1--2.2]{BrandoleseCortezJFA2014} established finite-time wave breaking for $u_0\in H^s(\mathbb S^1)$, $s>3/2$, under $u_0'(x_0)<-\beta|u_0(x_0)|$ for an explicit admissible coefficient $\beta\in(0,1)$.
They also proved that a global periodic strong solution vanishing at one space-time point must be identically zero \cite[Corollary~1.2]{BrandoleseCortezJFA2014}.
On $\R$, their Corollary~7.1 excludes a positive velocity value to the left of a negative one at any time in a global strong solution.
The same corollary implies finite-time wave breaking for nonzero $u_0\in H^s(\R)$, $s>3/2$, satisfying $u_0(x)=o(e^{-|x|})$ as $|x|\to\infty$.

The initial momentum is denoted by $m_0=u_0-u_0''$.
Constantin and Escher \cite[Theorem~3.5]{ConstantinEscher1998Pisa}
proved global existence for $H^3(\R)$ data with integrable momentum of
one sign.
Constantin \cite[Theorems~4.1 and~4.4]{Constantin2000} removed the
integrability assumption and proved global existence for $H^3(\R)$
data in each of the following cases: $m_0\ge0$ on $\R$, $m_0\le0$ on
$\R$, or $m_0$ has the ordered sign pattern
\begin{equation}\label{eq:global-sign}
m_0(x)\le0\quad(x\le b),\qquad
m_0(x)\ge0\quad(x\ge b)
\end{equation}
for some $b\in\R$. These solutions satisfy
\[
u_x(t,x)\ge-|u(t,x)|\ge-\frac1{\sqrt2}\|u_0\|_{H^1}
\qquad(t\ge0,\ x\in\R),
\]
and, in the one-sign case, $|u_x|\le|u|$. By persistence of regularity (Lemma~\ref{lem:local}), the same conclusions hold in $H^s(\R)$ for $s\ge3$ and in $H^\infty(\R)$.

In his original treatment, McKean \cite{McKean1998}, subsequently
corrected in \cite{McKean1999}, assumed that the initial momentum had
only finitely many proper changes of sign. His later characterization
\cite{McKean2004} does not impose this restriction.
For $u_0\in H^3(\R)$ with $m_0\in L^1(\R)$, McKean's characterization \cite{McKean2004}, in the formulation recalled in \cite[Section 2.2]{Brandolese2014}, states that
\begin{equation}\label{eq:MCcriterion}
T^*<\infty
\quad\Longleftrightarrow\quad
\exists\,a<b:\quad m_0(a)>0>m_0(b).
\end{equation}
Equivalently, the three sign arrangements above describe all data
giving global strong solutions in this integrable-momentum setting.
Theorem~\ref{thm:momentum-iff} extends the characterization to
$H^s(\R)$, $s>5/2$, without imposing integrability of the initial momentum.

\subsection{Main results}

Our first result characterizes wave breaking by the presence of a
positive value of the initial momentum to the left of a negative one.

\begin{theorem}[Momentum characterization of wave breaking]\label{thm:momentum-iff}
Let $u_0\in H^s(\R)$, $s>5/2$, and set $m_0=u_0-u_0''$. Then the maximal strong solution of \eqref{eq:CH} satisfies
\begin{equation}\label{eq:momentum-iff-main}
T^*<\infty
\quad\Longleftrightarrow\quad
\exists\,a<b:\quad m_0(a)>0>m_0(b).
\end{equation}
Equivalently, the solution is global if and only if $m_0\ge0$ on $\R$, $m_0\le0$ on $\R$, or $m_0$ satisfies \eqref{eq:global-sign} for some $b\in\R$. If $T^*<\infty$, wave breaking occurs in the sense of \eqref{eq:breaking}.
\end{theorem}

\begin{remark}[Scope of the momentum characterization]\label{rem:momentum-scope}
Theorem~\ref{thm:momentum-iff} does not require $m_0\in L^1(\R)$. As in McKean's later characterization \cite{McKean2004}, no restriction is imposed on the number of sign changes. In particular, the theorem applies to the smooth profiles with nonintegrable momentum in \eqref{eq:slow-initial}. The absence of an $L^1$ hypothesis in the global-existence direction is consistent with \cite[Remark 4.2]{Constantin2000}.
\end{remark}

\Needspace{16\baselineskip}
Theorem~\ref{thm:momentum-iff} determines which initial data lead to wave breaking.
Fix an initial datum $u_0$ in this class.
The standard energy estimates underlying the local well-posedness theory
\cite[Sections~3--4]{LiOlver2000}, together with Theorem~\ref{thm:momentum-iff}, give
\[
\frac{c_s}{\|u_0\|_{H^s}}\le T^*(u_0)<\infty,
\]
where $c_s>0$ depends only on $s$.
Energy control and the conservative continuation
\cite[Theorem~2 and~(4.8)]{BressanConstantin2007Conservative}
provide the profile at the first wave-breaking time:
\[
u_*(x):=\lim_{t\uparrow T^*(u_0)}u(t,x),
\qquad u_*\in C^{0,1/2}(\R).
\]
Let $\alpha(u_0)$ denote its sharp local H\"older exponent, characterized in the scale $0<\beta<1$ by
\[
\begin{aligned}
u_*&\in C_{\mathrm{loc}}^{0,\beta}(\R)
&&\text{for every }0<\beta<\alpha(u_0),\\
u_*&\notin C_{\mathrm{loc}}^{0,\beta}(\R)
&&\text{for every }\alpha(u_0)<\beta<1.
\end{aligned}
\]
Thus $\alpha(u_0)$ records the least local regularity of the terminal profile generated by this particular initial datum.
The classification thus leads to the following two precise questions about the initial data.

\par\smallskip\noindent
{\bfseries\boldmath Question 1. Determine the exact wave-breaking time $T^*(u_0)$ in terms of $u_0$.\par}
\smallskip\noindent
{\bfseries\boldmath Question 2. Determine the sharp H\"older exponent $\alpha(u_0)$ in terms of $u_0$.\par}
\smallskip

Our second result gives a sufficient condition at the lower regularity $s>3/2$ by retaining one-sided weighted remainders in the evolution along characteristics.

\begin{theorem}[A weighted criterion for wave breaking]\label{thm:refined-window}
Let $u_0\in H^s(\R)$, $s>3/2$. Suppose that there exists $x_0\in\R$ such that, with
\[
A(0)=u_0(x_0)-u_0'(x_0),\qquad
B(0)=-u_0(x_0)-u_0'(x_0),
\]
and
\[
\begin{aligned}
E_+(0)&=\frac12\int_{x_0}^\infty (u_0(y)+u_0'(y))^2\dd y,\\
R_+(0)&=\frac12\int_{x_0}^\infty e^{x_0-y}(u_0(y)+u_0'(y))^2\dd y,\\
R_-(0)&=\frac12\int_{-\infty}^{x_0} e^{y-x_0}(u_0(y)-u_0'(y))^2\dd y,
\end{aligned}
\]
the following inequalities hold:
\begin{equation}\label{eq:refined-initial-conditions}
\begin{gathered}
A(0)\ge0,\qquad A(0)+R_-(0)>0,\\
R_+(0)>\max\{-B(0),0\}\sqrt{E_+(0)-R_+(0)}.
\end{gathered}
\end{equation}
Then $T^*<\infty$, and \eqref{eq:breaking} holds.
\end{theorem}

\begin{remark}[Comparison with Brandolese's pointwise criterion]\label{rem:weighted-criteria-comparison}\label{rem:rationalbase}
Theorem~\ref{thm:refined-window} strictly extends \eqref{eq:pointcondition} within the same regularity range. Indeed, if \eqref{eq:pointcondition} holds at $x_0$, then
\[
A(0)>0,\qquad B(0)>0.
\]
Since $u_0\in C^1(\R)$, the function $u_0-u_0'$ is positive in a left neighborhood of $x_0$, while $u_0+u_0'$ is negative in a right neighborhood. Hence
\[
R_-(0)>0,\qquad 0<R_+(0)\le E_+(0),
\]
which imply \eqref{eq:refined-initial-conditions}.

The extension is strict. For
\[
u_0(x)=\frac1{1+x^2}\in H^\infty(\R),
\]
one has
\[
u_0'(x)+|u_0(x)|=\frac{(x-1)^2}{(1+x^2)^2}\ge0
\qquad(x\in\R),
\]
so \eqref{eq:pointcondition} fails everywhere. At $x_0=1$, however,
\[
u_0(1)=\frac12,\qquad u_0'(1)=-\frac12,\qquad A(0)=1,\qquad B(0)=0,
\]
and
\[
R_-(0)\ge0,\qquad
R_+(0)=\frac12\int_1^\infty e^{1-y}\frac{(y-1)^4}{(1+y^2)^4}\dd y>0.
\]
Consequently, Theorem~\ref{thm:refined-window} applies.
\end{remark}

Brandolese's pointwise criterion and the continuation criterion give a
finite-time characterization in terms of the same inequality evaluated
along the evolution.

\begin{theorem}[A finite-time characterization of wave breaking]\label{thm:restart}
Let $u_0\in H^s(\R)$, $s>3/2$, and let $u$ be the maximal strong solution of \eqref{eq:CH}. Then
\begin{equation}\label{eq:restartcondition}
T^*<\infty
\quad\Longleftrightarrow\quad
\exists\,t_1\in[0,T^*),\ x_1\in\R:\quad
u_x(t_1,x_1)<-|u(t_1,x_1)|.
\end{equation}
Whenever these equivalent conditions hold, \eqref{eq:breaking} holds.
\end{theorem}

Theorems~\ref{thm:refined-window} and \ref{thm:restart} apply throughout the range $s>3/2$, which is not fully covered by the assumption $s>5/2$ in Theorem~\ref{thm:momentum-iff}.

\subsection{Motivation and strategy}

Theorem~\ref{thm:restart} reduces the wave-breaking problem to finding
a time and a point where Brandolese's inequality holds. This motivates
using one-sided weighted terms to derive a stronger initial-data
criterion. It also provides the restriction on global solutions used
in the momentum characterization.

Let $q_t(t,a)=u(t,q(t,a))$ with $q(0,a)=a$, and write $q=q(t,a)$ along a fixed label. We use
\[
A=(u-u_x)(t,q),\qquad B=(-u-u_x)(t,q),\qquad
R_\pm=\left(P\pm P_x-\frac12u^2\right)(t,q).
\]
Here $R_\pm\ge0$ are the one-sided quadratic remainders appearing in Theorem~\ref{thm:refined-window}, evaluated at time $t$ with endpoint $q(t,a)$. The characteristic equations give
\begin{equation}\label{eq:intro-AB}
A'=\frac12AB+R_-,\qquad B'=\frac12AB+R_+,
\end{equation}
and the exponential weights reveal the monotonicity
\begin{equation}\label{eq:intro-weighted}
(e^qA)'=e^q\left(\frac12A^2+R_-\right)\ge0,\qquad
(e^{-q}B)'=e^{-q}\left(\frac12B^2+R_+\right)\ge0.
\end{equation}
The pointwise criterion is equivalent to $A>0$ and $B>0$ on the same
trajectory at the same time. Every global strong solution therefore
satisfies $\min\{A,B\}\le0$, or equivalently $u_x\ge-|u|$.

Theorem~\ref{thm:refined-window} retains these contributions to allow initial profiles that do not satisfy $A(0)>0$ and $B(0)>0$. The main issue is to control the evolution of $R_+$ when $B$ is initially nonpositive. Introducing its unweighted counterpart,
\[
E_+(t)=\frac12\int_{q(t)}^\infty
       (u(t,y)+u_y(t,y))^2\dd y,
\]
allows the nonlinear interaction to be estimated through the difference $E_+-R_+$. For $A(0)>0$, the global-existence hypothesis forces signs on the moving right half-line that lead to the identities and estimates
\begin{equation}\label{eq:intro-loss}
E_+'=u(t,q)R_+,\qquad
0\le(E_+-R_+)'\le R_+\sqrt{E_+-R_+}.
\end{equation}
These estimates explain the combination of initial quantities in \eqref{eq:refined-initial-conditions}: in the remaining case $B<0$, the strict remainder condition ensures $E_+-R_+>0$ and gives $h(0)>0$ for
\[
h=\frac{R_+}{-B}-\sqrt{E_+-R_+}
\]
whose evolution preserves positivity and yields the Riccati inequality $h'\ge h^2$. Section~\ref{sec:negative-gap} establishes these relations at regularity $s>3/2$ and treats $A(0)=0$ by a short-time restart. The resulting contradiction proves finite-time wave breaking.

The proof of Theorem~\ref{thm:momentum-iff} starts from the finite-time characterization in Theorem~\ref{thm:restart}. Under the global-existence hypothesis, this characterization, energy conservation, and the characteristic equation for $u_x$ give
\[
\begin{gathered}
\min\{A,B\}\le0,\qquad u_x\ge-|u|,\\
|u|\le M_0,\qquad |u_x|\le M_1,\qquad |A|,|B|\le M_2,\\
M_0=\frac{\|u_0\|_{H^1}}{\sqrt2},\qquad
M_1=\max\{M_0,\|u_0'\|_\infty\},\qquad M_2=M_0+M_1.
\end{gathered}
\]
These uniform bounds, established in Lemma~\ref{lem:mom-identities}, provide the starting point for the local positivity lemma.

The main difficulty is to pass from the sign of the momentum $m=u-u_{xx}$ to the sign of $A$. On a bounded interval $I$ where $m_0>0$, momentum transport gives
\begin{equation}\label{eq:intro-momentum}
m(t,q(t,a))q_a(t,a)^2=m_0(a),\qquad q_a(t,a)>0,
\end{equation}
and leads to the quantities
\begin{equation}\label{eq:intro-momentum-quantities}
\begin{aligned}
K_{ab}
&:=\left(\int_a^b\sqrt{m_0(r)}\dd r\right)^2
 =\left(\int_{q(t,a)}^{q(t,b)}\sqrt{m(t,y)}\dd y\right)^2>0,\\
L_{ab}(t)&:=q(t,b)-q(t,a),\qquad a<b,\quad [a,b]\subset I.
\end{aligned}
\end{equation}
If $A$ remained nonpositive on all these trajectories, the weighted estimates would give, for $a<b<c$ in $I$,
\[
-A(t,r)\ge K_{bc}>0\quad(a\le r\le b),
\qquad
0<L_{ab}(t)\le\overline{L}_{ab}:=\log\frac{M_2}{K_{bc}}.
\]
The contradiction then comes from the characteristic flow. If $B$ also remains nonpositive, $u_x$ stays uniformly positive on a smaller transported interval, forcing $L_{ab}(t)\to\infty$. If $B$ becomes positive, its weighted monotonicity allows the flow to be restarted on an interval where
\[
u<0<m,\qquad u_{xx}<0,\qquad q_{aa}\le0.
\]
After this restart and relabelling, the interval-length bounds and concavity yield a positive lower bound for a ratio of flow derivatives, whereas its evolution forces decay:
\[
\inf_{t\ge0}\frac{q_a(t,b)}{q_a(t,a)}>0,
\qquad
\frac{q_a(t,b)}{q_a(t,a)}\longrightarrow0.
\]
Thus, under global existence, Lemma~\ref{lem:mom-exclusion} establishes
\[
m_0>0\ \text{on }I
\quad\Longrightarrow\quad
A(t,a)>0\quad\text{for some }t\ge0,\ a\in I.
\]

Reflection gives the corresponding statement for $B$ on an interval of negative momentum. Consequently, a positive momentum value to the left of a negative one produces labels $\alpha<\beta$ and a common time $T$ such that
\[
A(T,\alpha)>0,\qquad B(T,\beta)>0.
\]
The monotonicity of $e^qA$ and $e^{-q}B$ in \eqref{eq:intro-weighted} preserves these signs until the common time. Combining them with the global restriction gives
\[
\begin{aligned}
B(T,\alpha)\le0
&\quad\Longrightarrow\quad u(T,q(T,\alpha))>0,\\
A(T,\beta)\le0
&\quad\Longrightarrow\quad u(T,q(T,\beta))<0.
\end{aligned}
\]
Since $q(T,\alpha)<q(T,\beta)$, this places a positive velocity value to the left of a negative one. Such an arrangement is excluded by $u_x\ge-|u|$: on a positive component,
\[
\partial_x(e^xu)=e^x(u+u_x)\ge0,
\]
so a positive value cannot reach zero to its right. This contradiction
proves the wave-breaking implication. The converse follows from
preservation of the remaining momentum sign arrangements and the
continuation criterion.

The finite-time characterization also motivates monitoring the
quantity $-u_x(t,q)-|u(t,q)|$. The time $t_{\mathrm{in}}^{\mathrm{num}}$
records the first numerical detection of the pointwise inequality
using a prescribed positive tolerance. The flow Jacobian $J=q_a$
measures local compression. The time $t_J^{\mathrm{num}}$ records when
its computed minimum reaches a prescribed small threshold. We check
these times by refining the spatial grid, reducing the time step, and
enlarging the truncated label domain.

\medskip
\noindent The rest of the paper is organized as follows.

\noindent\textbf{Section~\ref{sec:preliminaries}.}
We collect the local theory and the characteristic and momentum identities.

\noindent\textbf{Section~\ref{sec:global-sharp}.}
We establish the sharpness of the pointwise coefficient and prove the
finite-time characterization.

\noindent\textbf{Section~\ref{sec:numerical}.}
We describe the Lagrangian numerical method and examine rational
profiles with integrable momentum.

\noindent\textbf{Section~\ref{sec:negative-gap}.}
We prove the weighted criterion for wave breaking.

\noindent\textbf{Section~\ref{sec:beyond}.}
We examine slowly decaying profiles with nonintegrable momentum and
their numerical evolution.

\noindent\textbf{Section~\ref{sec:momentum-iff-proof}.}
We prove the momentum characterization, classify the slowly decaying
family, and give an $H^2$ example for the weighted criterion.

\section{Preliminaries}\label{sec:preliminaries}

We collect the local theory and the identities used in the proofs.
We first recall the strong-solution theory and the wave-breaking alternative.

\begin{lemma}[{\cite{ConstantinEscher1998,LiOlver2000}}]\label{lem:local}
Let $u_0\in H^s(\R)$, $s>3/2$. Equation \eqref{eq:CH} admits a unique maximal strong solution
\begin{equation}\label{eq:solutionclass}
u\in C([0,T^*);H^s(\R))
\cap C^1([0,T^*);H^{s-1}(\R)).
\end{equation}
For every $t<T^*$,
\begin{equation}\label{eq:amplitudebound}
\|u(t)\|_{H^1}=\|u_0\|_{H^1},
\qquad
\|u(t)\|_{L^\infty}\le\frac1{\sqrt2}\|u_0\|_{H^1}.
\end{equation}
If $T^*<\infty$, then
\begin{equation}\label{eq:continuation}
\liminf_{t\uparrow T^*}\inf_{x\in\R}u_x(t,x)=-\infty.
\end{equation}
The solution depends continuously on the initial data on every compact subinterval of $[0,T^*)$. If $u_0\in H^{s_1}(\R)$ for some $s_1>s$, then the higher regularity persists on the same maximal interval.
\end{lemma}

The following one-sided convolution estimates will be used repeatedly.

\begin{lemma}[{\cite[(4.6)--(4.7)]{ConstantinEscher1998}}]\label{lem:convolution}
For every real-valued $v\in H^1(\R)$,
\begin{equation}\label{eq:onesided}
\begin{aligned}
(p-p_x)*\left(v^2+\frac12v_x^2\right)&\ge\frac12v^2,\\
(p+p_x)*\left(v^2+\frac12v_x^2\right)&\ge\frac12v^2.
\end{aligned}
\end{equation}
Consequently,
\begin{equation}\label{eq:Pbounds}
P-P_x\ge\frac12u^2,\qquad
P+P_x\ge\frac12u^2,\qquad
P\ge\frac12u^2.
\end{equation}
\end{lemma}

We next recall the characteristic flow map and its evolution identities.

\begin{lemma}[{\cite{McKean1998}}]\label{lem:flow}
Let $u$ be the solution in \eqref{eq:solutionclass}, and define $q$ by
\begin{equation}\label{eq:flow}
q_t(t,a)=u(t,q(t,a)),\qquad q(0,a)=a.
\end{equation}
For every $t<T^*$, the map $q(t,\cdot)$ is an increasing $C^1$ diffeomorphism of $\R$, with
\begin{equation}\label{eq:flowderivative}
\begin{aligned}
\partial_tq_a(t,a)&=u_x(t,q(t,a))q_a(t,a),\qquad q_a(0,a)=1,\\
q_a(t,a)&=\exp\left(\int_0^t u_x(r,q(r,a))\dd r\right)>0.
\end{aligned}
\end{equation}
For each fixed label $a$, the functions $u(t,q(t,a))$ and $u_x(t,q(t,a))$ are continuously differentiable in $t$, and
\begin{equation}\label{eq:char-system}
\begin{aligned}
\frac{\mathrm d}{\mathrm dt}u(t,q(t,a))
&=-P_x(t,q(t,a)),\\
\frac{\mathrm d}{\mathrm dt}u_x(t,q(t,a))
&=\left(u^2-\frac12u_x^2-P\right)(t,q(t,a)).
\end{aligned}
\end{equation}
\end{lemma}

\subsection{Weighted characteristic identities}\label{sec:common-identities}

For a fixed label $a$, set
\begin{equation}\label{eq:core-ABdef}
\begin{aligned}
A(t,a)&=(u-u_x)(t,q(t,a)),\\
B(t,a)&=(-u-u_x)(t,q(t,a)),
\end{aligned}
\end{equation}
and define
\begin{equation}\label{eq:core-Rdef}
\begin{aligned}
R_-(t,a)
&=\frac12\int_{-\infty}^{q(t,a)}
e^{y-q(t,a)}(u_y(t,y)-u(t,y))^2\dd y,\\
R_+(t,a)
&=\frac12\int_{q(t,a)}^\infty
e^{q(t,a)-y}(u_y(t,y)+u(t,y))^2\dd y.
\end{aligned}
\end{equation}
These integrals are finite, and
\begin{equation}\label{eq:mom-AB-relations}
u(t,q(t,a))=\frac{A(t,a)-B(t,a)}2,\qquad
u_x(t,q(t,a))=-\frac{A(t,a)+B(t,a)}2.
\end{equation}
When the label is fixed, we write $q,A,B,R_\pm$ without displaying $a$.

The next lemma records McKean's weighted identities in this notation.

\begin{lemma}[{\cite[Section~2, (3)--(4)]{McKean1998}}]\label{lem:common-AB}
For the solution in \eqref{eq:solutionclass}, $A$ and $B$ are continuously differentiable in time, and $R_\pm$ are continuous. Moreover,
\begin{equation}\label{eq:core-residual}
R_-=\left(P-P_x-\frac12u^2\right)(t,q)\ge0,\qquad
R_+=\left(P+P_x-\frac12u^2\right)(t,q)\ge0,
\end{equation}
and
\begin{equation}\label{eq:core-exactAB}
A'=\frac12AB+R_-,
\qquad
B'=\frac12AB+R_+.
\end{equation}
Equivalently,
\begin{equation}\label{eq:refined-weighted-AB}
\begin{aligned}
\frac{\mathrm d}{\mathrm dt}(e^qA)
&=e^q\left(\frac12A^2+R_-\right)\ge0,\\
\frac{\mathrm d}{\mathrm dt}(e^{-q}B)
&=e^{-q}\left(\frac12B^2+R_+\right)\ge0.
\end{aligned}
\end{equation}
\end{lemma}

\subsection{Momentum identities}\label{sec:common-momentum}

Write
\begin{equation}\label{eq:momentumdef}
m=u-u_{xx},\qquad m_0=u_0-u_0''.
\end{equation}
At the regularity used in Theorem~\ref{thm:momentum-iff}, the momentum is continuous and satisfies the following identities.

\begin{lemma}[{\cite[pp.~867--870]{McKean1998}}]\label{lem:common-momentum}
Assume $u_0\in H^s(\R)$ with $s>5/2$. Then $q(t,\cdot)$ is an increasing $C^2$ diffeomorphism, and
\begin{equation}\label{eq:mom-transport}
\begin{aligned}
m(t,q(t,a))q_a(t,a)^2&=m_0(a),\\
\frac{q_{aa}(t,a)}{q_a(t,a)}
&=\int_0^t u_{xx}(r,q(r,a))q_a(r,a)\dd r.
\end{aligned}
\end{equation}
For every $t<T^*$ and $x\in\R$,
\begin{equation}\label{eq:mom-Green}
\begin{aligned}
(u-u_x)(t,x)
&=\int_{-\infty}^x e^{y-x}m(t,y)\dd y,\\
(u+u_x)(t,x)
&=\int_x^\infty e^{x-y}m(t,y)\dd y.
\end{aligned}
\end{equation}
\end{lemma}

\section{Sharpness and a finite-time characterization of wave breaking}\label{sec:global-sharp}

In this section, we first show that the coefficient in \eqref{eq:pointcondition} is optimal and that equality alone does not imply wave breaking.
We then prove Theorem~\ref{thm:restart} by applying Brandolese's criterion to the solution at a later time and using the wave-breaking alternative.

\subsection{Sharpness of the pointwise coefficient}

\begin{proposition}\label{prop:sharp}
In a sufficient criterion of the form
\begin{equation}\label{eq:ccriterion}
\exists\,x_0\in\R:\quad u_0'(x_0)<-c|u_0(x_0)|
\quad\Longrightarrow\quad T^*<\infty,
\end{equation}
valid for every $u_0\in H^\infty(\R)$, the coefficient $c=1$ cannot be decreased.
Moreover, the strict inequality in \eqref{eq:pointcondition} cannot be replaced by a non-strict inequality without additional assumptions.
\end{proposition}

\begin{proof}
Choose
\begin{equation}\label{eq:positiveinitialmomentum}
0\not\equiv m_0\in C_c^\infty((-1,0)),\qquad m_0\ge0,
\qquad u_0=p*m_0.
\end{equation}
Then $u_0\in H^\infty(\R)$, and the corresponding solution is global by \cite[Theorem~4.1]{Constantin2000}.
For every $x\ge0$,
\begin{equation}\label{eq:exponentialtail}
\begin{aligned}
u_0(x)
&=\frac12\int_{-1}^0 e^{-(x-y)}m_0(y)\dd y
=Ce^{-x},\\
C&=\frac12\int_{-1}^0 e^ym_0(y)\dd y>0.
\end{aligned}
\end{equation}
Hence, for every $c<1$,
\begin{equation}\label{eq:sharpcounterexample}
u_0'(x)=-u_0(x)=-|u_0(x)|<-c|u_0(x)|,
\qquad x\ge0.
\end{equation}
Since this solution is global, \eqref{eq:ccriterion} fails for every $c<1$.
The same example satisfies $u_0'=-|u_0|$ on $[0,\infty)$, so equality alone does not imply finite-time wave breaking.
\end{proof}

For the profile in \eqref{eq:exponentialtail}, every $x_0\ge0$ satisfies
\[
R_+(0)=\frac12\int_{x_0}^\infty
e^{x_0-y}(u_0'(y)+u_0(y))^2\dd y=0.
\]
Thus the strict inequality in \eqref{eq:refined-initial-conditions} fails at these equality points.

\subsection{The finite-time characterization}\label{sec:restart-proof}

\begin{proof}[Proof of Theorem~\ref{thm:restart}]
\emph{Sufficiency.}
If \eqref{eq:restartcondition} holds at $(t_1,x_1)$, apply
\cite[Corollary~2.3]{Brandolese2014} to the solution restarted at $t_1$.
Uniqueness and maximality give $T^*-t_1<\infty$.

\emph{Necessity.}
If $T^*<\infty$, the amplitude bound and continuation criterion in
Lemma~\ref{lem:local} yield $t_1<T^*$ and $x_1\in\R$ such that
\begin{equation}\label{eq:restart-necessity}
u_x(t_1,x_1)<-\frac1{\sqrt2}\|u_0\|_{H^1}
\le-|u(t_1,x_1)|.
\end{equation}
This proves \eqref{eq:restartcondition}; \eqref{eq:breaking}
follows from Lemma~\ref{lem:local}.
\end{proof}

\section{Examples with integrable momentum: criteria and numerical observations}\label{sec:numerical}

In this section, we first recall a characterization of wave breaking along a fixed characteristic in terms of the flow derivative.
We then describe the associated numerical method and apply it to a family of rational initial profiles with integrable momentum.
The numerical observations are compared with the pointwise and momentum criteria.

\subsection{A Lagrangian characterization of wave breaking}

Along the characteristic flow \eqref{eq:flow}, set $J(t,a)=\partial_a q(t,a)$, which is positive by \eqref{eq:flowderivative}.
The following Lagrangian criterion relates wave breaking along a fixed characteristic to degeneration of $J$.
McKean's argument uses only the uniform bounds for $u$ and $P$ following from energy conservation and the characteristic identities in Lemma~\ref{lem:flow}, so it applies at the present regularity.

\begin{proposition}[{\cite[Section~4, Item~1]{McKean1998}}]\label{thm:lagrangian}
Let $u_0\in H^s(\R)$, $s>3/2$, and let $u$ be the maximal strong solution of \eqref{eq:CH}, with maximal existence time $T^*$.
For every fixed label $a_0\in\R$ and finite $\tau\in(0,T^*]$,
\begin{equation}\label{eq:lagrangian-equivalence}
 \lim_{t\uparrow\tau}J(t,a_0)=0
 \quad\Longleftrightarrow\quad
 \lim_{t\uparrow\tau}u_x(t,q(t,a_0))=-\infty.
\end{equation}
If these equivalent conditions hold, then $\tau=T^*<\infty$.
\end{proposition}

The equivalence concerns a fixed label $a_0$; it does not assert that every instance of wave breaking occurs at a prescribed label.
The minimum of $J$ over discrete nodes below is used only for numerical observation.

\subsection{Numerical method and indicators of wave breaking}\label{sec:lag-observe}

For the rational initial profiles \eqref{eq:rationalfamily} in Section~\ref{sec:MC-rational}, we use Proposition~\ref{thm:lagrangian} to observe degeneration of the characteristic flow.
Set $U(t,a)=u(t,q(t,a))$, $r=\sqrt{q_a}$, and $w=r_t$. By \eqref{eq:flow} and~\eqref{eq:char-system},
\begin{equation}\label{eq:lag-numerical-system}
 \left\{\begin{aligned}
 q_t&=U, & U_t&=-P_x(t,q),\\
 r_t&=w, & w_t&=\frac12(U^2-P(t,q))r,
 \end{aligned}\right.
 \quad
 (q,U,r,w)|_{t=0}=(a,u_0(a),1,\tfrac12u_0'(a)).
\end{equation}
Here
\begin{equation}\label{eq:lag-P-integral}
 P(t,q(t,a))=\frac12\int_{\R}e^{-|q(t,a)-q(t,b)|}
          \bigl(U(t,b)^2r(t,b)^2+2w(t,b)^2\bigr)\dd b.
\end{equation}
The quantity $P_x$ is obtained by differentiating the kernel.
Monotonicity of $q$ allows the integrals on the left and right to be evaluated recursively.
The label domain is truncated to $[-L_a,L_a]$, with a uniform grid in $\xi$ under the transformation $a=\ell\sinh\xi$.
We use cubic interpolation and two-point Gauss quadrature on each cell, together with the fourth-order Runge--Kutta method in time.
Positivity of $r_i$ and ordering of the nodes are checked at every stage.
The real-line integral is truncated directly, without periodic extension.
Below, $N$ denotes the total number of nodes, $L_a$ the truncation radius in the label variable, and $\Delta t_{\max}$ the maximum time step.

We monitor two numerical indicators and check their stability under refinement.

\paragraph{Numerical detection and refinement checks.}
The following conditions are checked in order over the observation interval $0\le t\le230$:
\begin{enumerate}
\item \textbf{Entry into the pointwise criterion:}
\[
 \max_{|a_i|<4\ell}\{-u_{x,i}(t)-|u_i(t)|\}>10^{-6}.
\]
The first time level satisfying this condition is denoted by $t_{\mathrm{in}}^{\mathrm{num}}$; it is set to $0$ if the condition already holds initially.
\item \textbf{Flow Jacobian threshold:} the discrete minimum satisfies $\min_iJ_i\le10^{-6}$.
The first time level satisfying this condition is denoted by $t_J^{\mathrm{num}}$.
At this time, we select a node $i$ attaining the minimum, check that $w_i<0$, and linearly extrapolate $r_i$ to zero to obtain
\begin{equation}\label{eq:CH-time-extrapolation}
 \widehat T=t_J^{\mathrm{num}}-\frac{2J_i}{(J_t)_i}
 =t_J^{\mathrm{num}}-\frac{r_i}{w_i}.
\end{equation}
\item \textbf{Stability under refinement:} at least three spatial grids are used, and the time step is halved on the finest grid.
For both $t_J^{\mathrm{num}}$ and $\widehat T$, the difference between the two finest grids must be less than $10^{-4}$, and the difference after halving the time step must be less than $10^{-5}$.
The change in $t_{\mathrm{in}}^{\mathrm{num}}$ must not exceed the original time step.
The truncated label domain is also doubled to check the stability of the recorded times.
\end{enumerate}

All three times are numerical records; $\widehat T$ is not a rigorous upper or lower bound for the lifespan.
In the tables in Sections~\ref{sec:classic-observe} and~\ref{sec:negative-core-observation}, every row reporting $t_J^{\mathrm{num}}$ and $\widehat T$ satisfies the above criteria and uses the finest spatial grid with maximum time step $0.01$.

\subsection{Examples with integrable momentum and McKean's criterion}\label{sec:MC}\label{sec:MC-rational}

Consider the family of initial profiles
\begin{equation}\label{eq:rationalfamily}
 u_{0,\ell}(x)=\frac{\ell^2}{\ell^2+x^2},\qquad \ell>0.
\end{equation}

These profiles belong to $H^\infty(\R)$, since $\partial_x^k u_{0,\ell}=O_\ell(|x|^{-2-k})$ at infinity for every integer $k\ge0$.
Since $u_{0,\ell}>0$,
\begin{equation}\label{eq:rationaloldcondition}
 u_{0,\ell}'(x)+|u_{0,\ell}(x)|
 =\frac{\ell^2\bigl((x-1)^2+\ell^2-1\bigr)}{(\ell^2+x^2)^2}.
\end{equation}
Thus Brandolese's pointwise criterion holds at some point if and only if $0<\ell<1$.
For $\ell=1$, the expression in \eqref{eq:rationaloldcondition} is nonnegative and vanishes only at $x=1$; for $\ell>1$, it is strictly positive everywhere.
The equality case $\ell=1$ satisfies Theorem~\ref{thm:refined-window}, as verified in Remark~\ref{rem:rationalbase}.

The initial momentum is
\begin{equation}\label{eq:rationalmomentumexplicit}
 m_{0,\ell}(x)
 =\frac{\ell^2\bigl[(x^2+\ell^2-3)^2+8\ell^2-9\bigr]}
        {(\ell^2+x^2)^3}.
\end{equation}
It belongs to $L^1(\R)$ for every $\ell>0$.
For $0<\ell<3/\sqrt8$, one has $\sqrt{3-\ell^2}>0$, and
\begin{equation}\label{eq:rationalMC-signs}
 m_{0,\ell}(0)=1+\frac2{\ell^2}>0,\qquad
 m_{0,\ell}\!\left(\sqrt{3-\ell^2}\right)
 =\frac{\ell^2(8\ell^2-9)}{27}<0.
\end{equation}
For $\ell\ge3/\sqrt8$, formula \eqref{eq:rationalmomentumexplicit} gives $m_{0,\ell}\ge0$.
Thus \eqref{eq:rationalMC-signs} and McKean's criterion \eqref{eq:MCcriterion} yield
\begin{equation}\label{eq:rationalMC-classification}
 \begin{cases}
 T^*<\infty,&0<\ell<3/\sqrt8,\\
 T^*=\infty,&\ell\geq3/\sqrt8.
 \end{cases}
\end{equation}
The exact threshold satisfies $1.06<3/\sqrt8<1.07$.
Numerical comparisons for the rational family are given in Section~\ref{sec:candidate-parameters}.

\subsection{Numerical observations for the rational family}\label{sec:classic-observe}\label{sec:candidate-parameters}

We first consider four parameter values, with maximum observation time $230$:
\begin{table}[H]
\centering\small
\setlength{\tabcolsep}{4pt}
\begin{tabular}{c|l|r|r|r}
 $\ell$ & \shortstack{Initial sign of\\$-u_0'-|u_0|$}
 & \shortstack{Entry time\\$t_{\mathrm{in}}^{\mathrm{num}}$}
 & \shortstack{Flow Jacobian\\threshold $t_J^{\mathrm{num}}$}
 & \shortstack{Extrapolated time\\$\widehat T$}\\\hline
 $0.8$ & \shortstack[l]{Positive for\\$2/5<x<8/5$} & $0$ & $3.055$ & $3.059$\\
 $0.9$ & \shortstack[l]{Positive for\\$|x-1|<\sqrt{19}/10$} & $0$ & $3.934$ & $3.940$\\
 $1.0$ & \shortstack[l]{Nonpositive; zero\\only at $x=1$} & $0.01$ & $7.156$ & $7.184$\\
 $1.1$ & Negative everywhere & Not detected & Not reached & ---\\
\end{tabular}
\caption{Numerical records for representative initial profiles.}\label{tab:classic-observe}
\end{table}

The spatial grids for the first two rows have $2049,4097,8193$ nodes; those for the third row have $4097,8193,16385$ nodes.
The table reports the results from the finest grid in each group.
These three rows use $L_a=64$, with checks performed on the finest grid by halving the time step and doubling the truncation radius.
The last row uses $N=16385$ and $L_a=512$, with integration up to $t=230$.
All rows use $\Delta t_{\max}=0.01$.
``Not detected'' and ``Not reached'' refer to observations up to $t=230$, and ``---'' means that no extrapolation is performed.

Finite-time wave breaking for $\ell=0.8,0.9$ is guaranteed by \cite[Corollary~2.3]{Brandolese2014}.
For $\ell=1.0$, it is guaranteed by Theorem~\ref{thm:refined-window}; the initial condition is verified in Remark~\ref{rem:rationalbase}.
The threshold for global existence is $3/\sqrt8\approx1.06066$, so the
solution for $\ell=1.1$ is global by \eqref{eq:rationalMC-classification}.

We next refine the parameter sampling by taking $\ell=1.01,1.02,\ldots,1.07$, with the same maximum observation time $230$.
Initially, the pointwise indicator $-u_0'-|u_0|$ is negative at every point.

\begin{table}[H]
\centering\small
\setlength{\tabcolsep}{4pt}
\begin{tabular}{c|l|r|r|r}
 $\ell$ & \shortstack{Initial sign of\\$-u_0'-|u_0|$}
 & \shortstack{Entry time\\$t_{\mathrm{in}}^{\mathrm{num}}$}
 & \shortstack{Flow Jacobian\\threshold $t_J^{\mathrm{num}}$}
 & \shortstack{Extrapolated time\\$\widehat T$}\\\hline
 $1.01$ & Negative everywhere & $10.00$ & $14.625$ & $14.707$\\
 $1.02$ & Negative everywhere & $12.00$ & $31.362$ & $31.465$\\
 $1.03$ & Negative everywhere & $13.59$ & $56.154$ & $56.296$\\
 $1.04$ & Negative everywhere & $59.87$ & $96.026$ & $96.239$\\
 $1.05$ & Negative everywhere & $191.04$ & Not reached & ---\\
 $1.06$ & Negative everywhere & Not detected & Not reached & ---\\
 $1.07$ & Negative everywhere & Not detected & Not reached & ---\\
\end{tabular}
\caption{Numerical records for rational profiles with negative initial pointwise indicator.}\label{tab:rational-candidates}
\end{table}

The first four rows use $N=65537,32769,32769,65537$, respectively, and the last three use $N=16385$.
The first two rows use $L_a=128$, and all other rows use $L_a=512$; all use $\Delta t_{\max}=0.01$.
For $\ell=1.01,1.04$, the three spatial grids have $16385,32769,65537$ nodes; for $\ell=1.02,1.03$, they have $8193,16385,32769$ nodes.
All four rows are checked on the finest grid with the time step halved to $0.005$ and the truncation radius doubled.
The entry time for $\ell=1.05$ is additionally checked using $N=8193,16385$, a halved time step, and an enlarged domain, with computations up to $230$ for both $L_a=512$ and $L_a=1024$.
The rows for $\ell=1.06,1.07$ report observations up to $230$ on the above $N=16385$ grid.
``Not detected'' and ``Not reached'' refer only to $t\le230$. We
extrapolate the time only when the flow Jacobian threshold is reached.

By \eqref{eq:rationalMC-classification}, finite-time wave breaking occurs for every $\ell=1.01,\ldots,1.06$, whereas the solution for $\ell=1.07$ is global.
The threshold $3/\sqrt8$ lies strictly between $1.06$ and $1.07$.
Failure to detect entry within a finite observation window does not imply global existence.

\section{A weighted criterion for wave breaking}\label{sec:negative-gap}

In this section, we prove Theorem~\ref{thm:refined-window} for $s>3/2$.
The proof combines the evolution identities for $E_+$ and $R_+$ with a weighted Cauchy--Schwarz estimate to obtain a Riccati inequality.

\begin{proof}[Proof of Theorem~\ref{thm:refined-window}]
\proofstep{Step 1: Weighted identities and positivity.}
Fix a point $x_0$ satisfying the hypotheses, write $q(t)=q(t,x_0)$, and use
the quantities $A,B,R_\pm$ from Lemma~\ref{lem:common-AB}. Set
\begin{equation}\label{eq:negative-notation}
 \begin{gathered}
 U(t)=u(t,q(t)),\qquad
 V(t,x)=u(t,x)+u_x(t,x),\\
 E_+(t)=\frac12\int_{q(t)}^{\infty}V(t,y)^2\dd y.
 \end{gathered}
\end{equation}
We first consider $A(0)>0$ and treat $A(0)=0$ at the end.
In particular,
\begin{equation}\label{eq:negative-shared-notation}
 V(t,q(t))=-B(t),\qquad
 U(t)=\frac{A(t)-B(t)}2.
\end{equation}
Suppose, for a contradiction, that $T^*=\infty$.
By \eqref{eq:refined-weighted-AB} and $A(0)>0$,
\[
 e^{q(t)}A(t)\ge e^{x_0}A(0)>0.
\]
By Theorem~\ref{thm:restart}, global existence implies
\begin{equation}\label{eq:refined-global-slope}
 u_x(t,x)\ge-|u(t,x)|\quad(t\ge0,\ x\in\R).
\end{equation}
Thus $A(t)>0$ implies $B(t)\le0$, and
\[
 U(t)=\frac{A(t)-B(t)}2>0.
\]
Fix $t$. If $u(t,\cdot)$ has a first zero $b$ to the right of $q(t)$,
then \eqref{eq:refined-global-slope} gives, on $[q(t),b)$,
\[
 \partial_x(e^xu(t,x))=e^x(u+u_x)(t,x)\ge0,\qquad
 u(t,x)\ge e^{q(t)-x}U(t)>0.
\]
Letting $x\uparrow b$ gives a contradiction. Combining this positivity with \eqref{eq:refined-global-slope}, we obtain
\begin{equation}\label{eq:refined-right-positive}
 u(t,y)>0,\qquad V(t,y)\ge0,
 \qquad t\ge0,\ y\ge q(t).
\end{equation}

\proofstep{Step 2: Evolution of $E_+$ and $R_+$ for $s>3/2$.}
For any label $b$, the characteristic equations \eqref{eq:char-system} for $u,u_x$, together with \eqref{eq:core-residual} and~\eqref{eq:core-Rdef}, give
\begin{equation}\label{eq:refined-transport}
 \frac{\dd}{\dd t}V(t,q(t,b))
 =\left(uV-\frac12V^2\right)(t,q(t,b))
 -\frac12\int_{q(t,b)}^{\infty}e^{q(t,b)-y}V(t,y)^2\dd y.
\end{equation}
We now justify differentiation of the integrals at the stated regularity.
Fix $T>0$. By Sobolev embedding,
\[
 V\in C([0,T];L^2\cap L^\infty),\qquad
 u,u_x\in C([0,T];L^\infty).
\]
The one-sided exponential kernel belongs to $L^1$, so the spatial function
corresponding to the right-hand side of \eqref{eq:refined-transport}
belongs to $C([0,T];L^2)$. By \eqref{eq:flowderivative},
the functions $q_b,q_b^{-1},q_{bt}$ are bounded on $[0,T]\times\R$.
Integrating \eqref{eq:refined-transport} in time and using the change-of-variables
formula, we obtain
\[
 V(t,q(t,\cdot))\in C^1([0,T];L^2),\qquad
 V(t,q(t,\cdot))^2\in C^1([0,T];L^1).
\]
We may therefore differentiate the following Lagrangian integrals in time:
\[
 \begin{aligned}
 E_+(t)&=\frac12\int_{x_0}^{\infty}V(t,q(t,b))^2q_b(t,b)\dd b,\\
 R_+(t)&=\frac12\int_{x_0}^{\infty}
 e^{q(t)-q(t,b)}V(t,q(t,b))^2q_b(t,b)\dd b.
 \end{aligned}
\]
The exponential weight is at most $1$, and the absolute value of its time
derivative is at most $2\sup_{0\le t\le T}\|u(t)\|_\infty$.
Thus all the resulting terms belong to $L^1$.
Substituting \eqref{eq:refined-transport}, using \eqref{eq:flow} and~\eqref{eq:flowderivative}, and writing $u_x=V-u$, we obtain
\begin{equation}\label{eq:refined-ER-derivatives}
 \begin{aligned}
 E_+'
 &=\frac12\int_q^\infty u(y)V(y)^2\dd y
 -\frac12\int_q^\infty V(y)
      \left(\int_y^\infty e^{y-z}V(z)^2\dd z\right)\dd y,\\
 R_+'
 &=UR_+-\frac12\int_q^\infty e^{q-y}V(y)
      \left(\int_y^\infty e^{y-z}V(z)^2\dd z\right)\dd y\\
 &=UR_+-\frac12\int_q^\infty e^{q-y}V(y)^2
      \left(\int_q^y V(z)\dd z\right)\dd y.
 \end{aligned}
\end{equation}
In the spatial integrals in this step, we suppress the common time variable.
Since $\partial_y(e^yu)=e^yV$,
\[
 \int_q^z e^{y-z}V(y)\dd y=u(z)-e^{q-z}U.
\]
Changing the order of integration in the double integral in $E_+'$ yields
\begin{equation}\label{eq:refined-E-exact}
 \begin{aligned}
 E_+'
 &=\frac12\int_q^\infty u(z)V(z)^2\dd z
 -\frac12\int_q^\infty V(z)^2
       \left(\int_q^z e^{y-z}V(y)\dd y\right)\dd z\\
 &=\frac12\int_q^\infty u(z)V(z)^2\dd z
 -\frac12\int_q^\infty V(z)^2[u(z)-e^{q-z}U]\dd z
 =UR_+.
 \end{aligned}
\end{equation}
These changes of integration order are justified. For example, the absolute
value of the first double integral is bounded above by
$\|V\|_2\|\mathbf1_{(-\infty,0]}e^{\cdot}*V^2\|_2$,
which is finite by Young's inequality and $V\in L^2\cap L^\infty$.

\proofstep{Step 3: A weighted Cauchy--Schwarz estimate.}
By \eqref{eq:refined-right-positive}, $V(t,y)\ge0$ for $y\ge q(t)$.
Hence \eqref{eq:refined-ER-derivatives} and~\eqref{eq:refined-E-exact} give
\[
 (E_+-R_+)'=\frac12\int_q^\infty V(y)
       \left(\int_y^\infty e^{q-z}V(z)^2\dd z\right)\dd y\ge0.
\]
Applying the Cauchy--Schwarz inequality gives
\begin{equation}\label{eq:refined-sharp-loss}
 \begin{aligned}
 [(E_+-R_+)']^2
 &\le\frac14
 \left[\int_q^\infty e^{q-y}V(y)^2
       \left(\int_y^\infty e^{q-z}V(z)^2\dd z\right)\dd y\right]\\
 &\qquad\times
 \left[\int_q^\infty e^{y-q}
       \left(\int_y^\infty e^{q-z}V(z)^2\dd z\right)\dd y\right]\\
 &=\frac14\left[\frac12
       \left(\int_q^\infty e^{q-y}V(y)^2\dd y\right)^2\right]
       \left[\int_q^\infty(1-e^{q-z})V(z)^2\dd z\right]\\
 &=R_+^2(E_+-R_+).
 \end{aligned}
\end{equation}
All integrands are nonnegative, so Tonelli's theorem applies to the changes
of integration order; the last line also shows that these integrals are finite.
Consequently,
\begin{equation}\label{eq:refined-loss-bound}
 E_+'=UR_+,\qquad
 0\le(E_+-R_+)'\le R_+\sqrt{E_+-R_+},\qquad
 R_+'\ge\bigl(U-\sqrt{E_+-R_+}\bigr)R_+.
\end{equation}
Since $R_+(0)>0$ by the initial condition, an integrating factor applied
to the last inequality gives $R_+(t)>0$. Moreover,
\[
 E_+(t)-R_+(t)=\frac12\int_{q(t)}^\infty
       (1-e^{q(t)-y})V(t,y)^2\dd y,
\]
so $E_+(t)-R_+(t)>0$. Otherwise, since $1-e^{q(t)-y}>0$ for $y>q(t)$,
we would have $V(t,y)=0$ for almost every $y>q(t)$.
By the definition \eqref{eq:core-Rdef}, this implies $R_+(t)=0$,
contradicting the strict positivity just established.

\proofstep{Step 4: The Riccati inequality.}
If $B(t_0)=0$ for some $t_0\ge0$, then
$B'=\tfrac12AB+R_+$ from \eqref{eq:core-exactAB} gives $B'(t_0)=R_+(t_0)>0$,
contradicting $B\le0$ under the global-existence hypothesis.
Thus $B(t)<0$ for all $t\ge0$. Define
\[
 h(t)=\frac{R_+(t)}{-B(t)}-\sqrt{E_+(t)-R_+(t)}.
\]
The initial condition gives $h(0)>0$. Since $A=2U+B$,
\[
 B'=UB+\frac12B^2+R_+,
 \qquad R_+'=UR_+-(E_+-R_+)'.
\]
Differentiating and using
\eqref{eq:refined-loss-bound}, we obtain
\begin{equation}\label{eq:refined-h-Riccati}
 \begin{aligned}
 h'
 &=\left(\frac{R_+}{-B}\right)^2+\frac12R_+
 -(E_+-R_+)'
   \left(\frac1{-B}+\frac1{2\sqrt{E_+-R_+}}\right)\\
 &\ge\left(\frac{R_+}{-B}\right)^2+\frac12R_+
 -R_+\sqrt{E_+-R_+}
   \left(\frac1{-B}+\frac1{2\sqrt{E_+-R_+}}\right)\\
 &=\frac{R_+}{-B}
       \left(\frac{R_+}{-B}-\sqrt{E_+-R_+}\right)
 =\frac{R_+}{-B}\,h.
 \end{aligned}
\end{equation}
First, an integrating factor gives $h(t)>0$. Then
$R_+/(-B)=h+\sqrt{E_+-R_+}\ge h$ yields $h'\ge h^2$.
Hence
\[
 0<\frac1{h(t)}\le\frac1{h(0)}-t,
\]
contradicting global existence. Therefore $T^*<\infty$, and
Lemma~\ref{lem:local} gives wave breaking in the sense of \eqref{eq:breaking}.

\proofstep{Step 5: The borderline case $A(0)=0$.}
If $A(0)=0$, then \eqref{eq:refined-initial-conditions} gives $R_-(0)>0$.
On the local existence interval, $u\in C_tH^s$ and continuity of the flow
ensure that $A,B,E_+,R_\pm$ are continuous.
By \eqref{eq:refined-weighted-AB},
\[
 e^{q(t)}A(t)=\int_0^t e^{q(r)}
       \left(\frac12A(r)^2+R_-(r)\right)\dd r>0
\]
for all sufficiently small positive times. At the same time, continuity
preserves the strict weighted inequality:
\[
 R_+(t)-\max\{-B(t),0\}\sqrt{E_+(t)-R_+(t)}>0.
\]
We may therefore choose $t_1\in(0,T^*)$ such that $A(t_1)>0$
and the preceding inequality holds. Applying the case already proved to the restarted solution
with initial data $u(t_1,\cdot)$ at the point $q(t_1)$ gives finite-time wave breaking.
\end{proof}

For the family of initial data with integrable momentum in
\eqref{eq:rationalfamily}, this theorem covers at least $0<\ell\le1.02$
(for $1\le\ell\le1.02$, the single choice $x_0=16/15$ verifies
\eqref{eq:refined-initial-conditions} throughout the interval).
In particular, it includes the two examples $\ell=1.01,1.02$ in
Table~\ref{tab:rational-candidates}, for which Brandolese's pointwise criterion fails everywhere initially.

\section{Examples with nonintegrable momentum and numerical observations}\label{sec:beyond}

We now consider a family of slowly decaying initial profiles with nonintegrable momentum.
We compare the applicability of the pointwise, weighted, and momentum criteria, and then examine the numerical evolution using the method of Section~\ref{sec:lag-observe}.

\subsection{Comparison of criteria for examples with nonintegrable momentum}\label{sec:slow-criteria}

\begin{remark}[A slowly decaying family]\label{rem:slow-example}
Consider the family of initial data
\begin{equation}\label{eq:slow-initial}
 u_{0,\ell}(x)=\frac{\ell}{\sqrt{\ell^2+x^2}},\qquad \ell\ge\frac12.
\end{equation}
For every integer $k\geq0$, $\partial_x^k u_{0,\ell}$ is smooth and is
$O_\ell(|x|^{-1-k})$ at infinity. Hence $u_{0,\ell}\in H^\infty(\R)$.

\textbf{(i) Brandolese's pointwise criterion.}
A direct calculation gives
\begin{equation}\label{eq:slow-allpoints}
 u_{0,\ell}'(x)+|u_{0,\ell}(x)|
 =\frac{\ell\bigl[(x-\tfrac12)^2+\ell^2-\tfrac14\bigr]}
        {(\ell^2+x^2)^{3/2}}\geq0.
\end{equation}
Thus, for $\ell\ge1/2$, Brandolese's pointwise criterion fails at every point.
When $\ell=1/2$, equality holds only at $x=1/2$; when $\ell>1/2$, the expression above is strictly positive everywhere.

\textbf{(ii) The weighted initial-data condition.}
When $\ell=1/2$, write $u_0=u_{0,1/2}$. At $x_0=1/2$,
\begin{equation}\label{eq:slow-critical}
 u_0(1/2)=\frac1{\sqrt2}>0,\qquad u_0'(1/2)=-\frac1{\sqrt2},
\end{equation}
\begin{equation}\label{eq:slow-remainder}
 \frac12\int_{1/2}^{\infty}e^{1/2-y}(u_0'(y)+u_0(y))^2\dd y
 =\frac12\int_{1/2}^{\infty}e^{1/2-y}
 \frac{(2y-1)^4}{(1+4y^2)^3}\dd y>0.
\end{equation}
This integral is finite. Restricting it to $1\leq y\leq3/2$ also gives the explicit lower bound
\[
 R_+(0)\geq\frac12\int_1^{3/2}\frac{e^{-1}}{10^3}\dd y
 =\frac{e^{-1}}{4000}>0.
\]
Moreover, $A(0)=\sqrt2$, $B(0)=0$, and $R_-(0)\ge0$.
Thus all the hypotheses of Theorem~\ref{thm:refined-window} hold, and $T^*<\infty$.

\textbf{(iii) The sign condition in McKean's criterion and nonintegrability.}
A direct calculation yields
\begin{equation}\label{eq:negative-family-momentum}
 m_{0,\ell}(x)
 =\frac{\ell\bigl[(\ell^2+x^2)^2-2x^2+\ell^2\bigr]}
        {(\ell^2+x^2)^{5/2}},\qquad
 \lim_{|x|\to\infty}|x|m_{0,\ell}(x)=\ell.
\end{equation}
Consequently, for every $\ell>0$, there exists $R>0$ such that
\[
 \int_{\R}|m_{0,\ell}(x)|\dd x
 \geq\int_R^\infty\frac{\ell}{2x}\dd x=\infty.
\]
Thus no member of this family satisfies the momentum integrability hypothesis required by McKean's criterion \eqref{eq:MCcriterion}.
When $1/2\le\ell<1/\sqrt3$,
\begin{equation}\label{eq:slow-signs}
 m_{0,\ell}(0)=1+\ell^{-2}>0,\qquad
 m_{0,\ell}(\sqrt2\,\ell)
 =\frac1{\sqrt3}\left(1-\frac1{3\ell^2}\right)<0.
\end{equation}
In this range, the regularity requirement and the momentum sign condition in McKean's criterion are satisfied; only the $L^1$ hypothesis fails.

\textbf{(iv) Constantin's global-existence criterion.}
For the family \eqref{eq:slow-initial}, set $z=x^2/\ell^2\geq0$ in the momentum formula \eqref{eq:negative-family-momentum}. Then
\[
 \frac{m_{0,\ell}(x)}{u_{0,\ell}(x)}
 =1-\frac{2z-1}{\ell^2(1+z)^2}.
\]
Therefore,
\[
 \max_{z\geq0}\frac{2z-1}{(1+z)^2}=\frac13,
 \qquad
 m_{0,\ell}\geq0\ \text{on }\R
 \quad\Longleftrightarrow\quad 1-\frac1{3\ell^2}\geq0.
\]
The threshold for nonnegative momentum is $1/\sqrt3\approx0.57735$, with $0.57<1/\sqrt3<0.58$.
Thus, when $\ell\ge1/\sqrt3$, Constantin's global-existence criterion \cite[Theorem~4.1]{Constantin2000} gives global existence of the smooth solution.
The sign of the momentum is preserved, and $u=p*m\geq0$, so $|u_x|\leq u$.
\end{remark}

\subsection{Numerical observations for the slowly decaying profiles}\label{sec:negative-core-observation}

We use the numerical method, numerical indicators of wave breaking, and time notation from Section~\ref{sec:lag-observe}.

The critical parameter for Brandolese's pointwise criterion is $\ell=0.50$.
At this parameter, the initial indicator is nonpositive and vanishes only at $x=1/2$.
When $\ell>0.50$, one has $-u_0'-|u_0|<0$ at every finite point initially.
The maximum observation time is $230$. When the flow Jacobian threshold
is reached, we stop the computation and record the extrapolated time.

\begin{table}[H]
\centering\small
\setlength{\tabcolsep}{4pt}
\begin{tabular}{c|l|r|r|r}
 $\ell$ & \shortstack[l]{Initial sign of\\$-u_0'-|u_0|$}
 & \shortstack{Entry time\\$t_{\mathrm{in}}^{\mathrm{num}}$}
 & \shortstack{Flow Jacobian\\threshold $t_J^{\mathrm{num}}$}
 & \shortstack{Extrapolated time\\$\widehat T$}\\\hline
 $0.50$ & \shortstack[l]{Nonpositive; zero\\only at $x=1/2$} & $0.01$ & $5.268$ & $5.279$\\
 $0.51$ & Negative everywhere & $3.35$ & $6.494$ & $6.512$\\
 $0.52$ & Negative everywhere & $6.28$ & $9.651$ & $9.680$\\
 $0.54$ & Negative everywhere & $10.48$ & $24.683$ & $24.739$\\
 $0.55$ & Negative everywhere & $22.07$ & $44.612$ & $44.709$\\
 $0.56$ & Negative everywhere & $56.83$ & $86.618$ & $86.752$\\
 $0.57$ & Negative everywhere & $219.00$ & Not reached & ---\\
 $0.58$ & Negative everywhere & Not detected & Not reached & ---\\
\end{tabular}
\caption{Numerical records for the slowly decaying initial profiles.}\label{tab:negative-core-parameters}
\end{table}

The first three rows use $N=16385$ and $L_a=128$;
the rows with $\ell=0.54,0.55$ use $N=32769$ and $L_a=256$;
and the row with $\ell=0.56$ uses $N=16385$ and $L_a=256$.
All six use $\Delta t_{\max}=0.01$ and pass the checks with three spatial grids, a halved time step on the finest grid, and a doubled truncation radius.
The last two rows use $N=16385$ and $L_a=512$, with maximum time steps $0.01,0.02$, respectively.
For $\ell=0.57$, additional checks under spatial refinement, time-step refinement, and domain enlargement all give the detection time $219.00$.
``Not detected'' and ``Not reached'' refer only to the numerical records
up to $t=230$. We extrapolate the time only when the flow Jacobian
threshold is reached.

\section{The momentum characterization of wave breaking}\label{sec:momentum-iff-proof}

In this section, we prove Theorem~\ref{thm:momentum-iff} for initial data $u_0\in H^s(\R)$ with $s>5/2$.
We first establish uniform bounds for global solutions and a positivity lemma on intervals of positive momentum, and then prove both implications.
We then apply the theorem to classify the slowly decaying family considered in Section~\ref{sec:beyond}. Finally, we give an $H^2$ example satisfying the weighted criterion but lying outside the regularity range of the momentum characterization.

\subsection{Uniform bounds for global solutions}

We use the flow from Lemma~\ref{lem:flow} and the identities in Lemmas~\ref{lem:common-AB} and~\ref{lem:common-momentum}.
We retain $A,B$ from \eqref{eq:core-ABdef} and abbreviate
$q=q(t,a)$ along a fixed trajectory.

\begin{lemma}[Uniform bounds for global solutions]\label{lem:mom-identities}
Let $M_0=\|u_0\|_{H^1}/\sqrt2$. If the solution exists globally, then
\begin{equation}\label{eq:mom-global-bounds}
 \begin{gathered}
 \min\{A(t,a),B(t,a)\}\le0,\qquad u_x(t,x)\ge-|u(t,x)|,\\
 |u(t,x)|\le M_0,\qquad |u_x(t,x)|\le M_1,
 \qquad |u(t,x)\pm u_x(t,x)|\le M_2,\\
 M_1:=\max\{M_0,\|u_0'\|_{L^\infty}\},\qquad M_2:=M_0+M_1.
 \end{gathered}
\end{equation}
\end{lemma}

\begin{proof}
By Theorem~\ref{thm:restart}, global existence implies
\[
 u_x(t,x)\ge-|u(t,x)|,\qquad t\ge0,\quad x\in\R.
\]
Moreover,
\[
 \min\{A(t,a),B(t,a)\}
 =-u_x(t,q(t,a))-|u(t,q(t,a))|.
\]
This proves the first line of \eqref{eq:mom-global-bounds}.
Lemma~\ref{lem:local} gives $|u|\le M_0$; in particular, $u_x\ge-M_0$.
On the other hand, along each trajectory, \eqref{eq:char-system} and~\eqref{eq:Pbounds} yield
\[
 \begin{aligned}
 \frac{\mathrm d}{\mathrm dt}u_x(t,q(t,a))
 &=\left(u^2-\frac12u_x^2-P\right)(t,q(t,a))\\
 &\le\frac12\bigl(u(t,q(t,a))^2-u_x(t,q(t,a))^2\bigr)\\
 &\le\frac12\bigl(M_0^2-u_x(t,q(t,a))^2\bigr).
 \end{aligned}
\]
Since $\max\{M_0,u_0'(a)\}$ is a constant supersolution of this scalar differential inequality, comparison gives
\[
 -M_0\le u_x(t,q(t,a))\le\max\{M_0,u_0'(a)\}
 \le\max\{M_0,\|u_0'\|_\infty\}=M_1.
\]
Since the flow is surjective, this estimate holds at every spatial point.
Finally, $|u\pm u_x|\le|u|+|u_x|\le M_0+M_1=M_2$ gives the desired uniform bounds.
\end{proof}

\subsection{Local sign analysis}

\begin{lemma}[A positivity lemma for intervals of positive momentum]\label{lem:mom-exclusion}
Suppose that the solution exists globally, that $I$ is a nonempty bounded open interval, and that $m_0>0$ on $I$.
Then there exist $t\ge0$ and $a\in I$ such that \mbox{$A(t,a)>0$}.
\end{lemma}

\begin{proof}
Suppose, to the contrary, that $A(t,a)\le0$ for all $t\ge0$ and $a\in I$.
Positive momentum rules out the zero solution, so $M_1,M_2>0$ in Lemma~\ref{lem:mom-identities}.

\proofstep{Step 1: A lower bound for $-A$ and an upper bound for the length of the image interval.}
For $a<b$ with $[a,b]\subset I$, define
\[
 K_{ab}=\left(\int_a^b\sqrt{m_0(r)}\dd r\right)^2>0,
 \qquad L_{ab}(t)=q(t,b)-q(t,a)>0.
\]
By \eqref{eq:mom-transport}, for $r\in I$,
\[
 m(t,q(t,r))=\frac{m_0(r)}{q_r(t,r)^2}>0,\qquad
 \sqrt{m(t,q(t,r))}\,q_r(t,r)=\sqrt{m_0(r)}.
\]
The change of variables $y=q(t,r)$ gives
\[
 \begin{aligned}
 \int_{q(t,a)}^{q(t,b)}\sqrt{m(t,y)}\dd y
 &=\int_a^b\sqrt{m(t,q(t,r))}\,q_r(t,r)\dd r\\
 &=\int_a^b\sqrt{m_0(r)}\dd r.
 \end{aligned}
\]
Squaring yields
\begin{equation}\label{eq:mom-local-mass}
 K_{ab}=\left(\int_{q(t,a)}^{q(t,b)}\sqrt{m(t,y)}\dd y\right)^2.
\end{equation}
All integrals here are over bounded intervals.

Using $m=u-u_{xx}$ and the first identity in \eqref{eq:mom-transport}, we have
\[
 \begin{aligned}
 \partial_x\bigl[e^x(u-u_x)\bigr]
 &=e^x\bigl[(u-u_x)+(u_x-u_{xx})\bigr]=e^xm,\\
 \partial_a\bigl[e^{q(t,a)}A(t,a)\bigr]
 &=e^{q(t,a)}m(t,q(t,a))q_a(t,a)
 =\frac{e^{q(t,a)}m_0(a)}{q_a(t,a)}>0.
 \end{aligned}
\]
Writing $\sqrt m=(e^{y/2}\sqrt m)e^{-y/2}$ and applying the Cauchy--Schwarz
inequality, we obtain
\begin{equation}\label{eq:mom-weighted-CS}
 \begin{aligned}
 K_{ab}
 &\le\left(\int_{q(t,a)}^{q(t,b)}e^ym(t,y)\dd y\right)
       \left(\int_{q(t,a)}^{q(t,b)}e^{-y}\dd y\right)\\
 &=\bigl[e^{q(t,b)}A(t,b)-e^{q(t,a)}A(t,a)\bigr]
   \bigl[e^{-q(t,a)}-e^{-q(t,b)}\bigr]\\
 &=-A(t,a)(1-e^{-L_{ab}})+A(t,b)(e^{L_{ab}}-1)\\
 &\le -A(t,a)(1-e^{-L_{ab}})\le -A(t,a).
 \end{aligned}
\end{equation}
The penultimate step uses $A(t,b)\le0$ and $e^{L_{ab}}-1>0$; the last step uses
$-A(t,a)\ge0$ and $0<1-e^{-L_{ab}}<1$.

For $a<b<c$ in $I$, the monotonicity of $e^{q(t,\cdot)}A(t,\cdot)$ with respect to the label gives
\[
 e^{q(t,b)}A(t,b)\ge e^{q(t,a)}A(t,a),\qquad
 -A(t,b)\le[-A(t,a)]e^{-L_{ab}(t)}.
\]
Combining \eqref{eq:mom-weighted-CS} on $[b,c]$ with $|A|\le M_2$, we obtain
\begin{equation}\label{eq:mom-length-upper}
 \begin{gathered}
 K_{bc}\le-A(t,b)\le[-A(t,a)]e^{-L_{ab}(t)}\le M_2e^{-L_{ab}(t)},\\
 0<L_{ab}(t)\le\overline{L}_{ab}:=\log\frac{M_2}{K_{bc}}.
 \end{gathered}
\end{equation}
For each fixed $[a,b]\subset I$, fix $c>b$ in $I$;
then $\overline{L}_{ab}$ is independent of time.
At the same time, for $r\in[a,b]$, applying \eqref{eq:mom-weighted-CS} on $[r,c]$ gives
\begin{equation}\label{eq:mom-A-lower}
 -A(t,r)\ge K_{rc}\ge K_{bc}>0\qquad(t\ge0).
\end{equation}
Here $K_{rc}\ge K_{bc}$ follows from $[b,c]\subset[r,c]$ and the nonnegativity of the integrand
$\sqrt{m_0}$.

\proofstep{Step 2: Excluding the case in which $B$ remains nonpositive.}
If $B(t,r)\le0$ for all $t\ge0$ and $r\in I$, fix $a<b<c$ in $I$. By \eqref{eq:mom-AB-relations},
\[
 u_x(t,q(t,r))=-\frac{A(t,r)+B(t,r)}2
 \ge\frac{-A(t,r)}2\ge\frac{K_{bc}}2
 \qquad(r\in[a,b]).
\]
The exponential formula \eqref{eq:flowderivative} gives
\[
 \begin{aligned}
 q_r(t,r)
 &=\exp\left(\int_0^t u_x(\tau,q(\tau,r))\dd\tau\right)
 \ge e^{K_{bc}t/2},\\
 L_{ab}(t)&=\int_a^b q_r(t,r)\dd r
 \ge(b-a)e^{K_{bc}t/2}\longrightarrow\infty.
 \end{aligned}
\]
This contradicts the uniform upper bound in \eqref{eq:mom-length-upper}.

\proofstep{Step 3: Restarting the flow and proving concavity.}
Otherwise, continuity and \eqref{eq:refined-weighted-AB} give
$t_0\ge0$ and a nonempty open interval $I_1\Subset I$ such that
\[
 \begin{gathered}
 A(t,r)\le0,\qquad
 e^{-q(t,r)}B(t,r)\ge e^{-q(t_0,r)}B(t_0,r)>0
 \qquad(t\ge t_0,\ r\in I_1).
 \end{gathered}
\]

Restart at $t_0$, using the current positions as the new labels:
\[
 \begin{gathered}
 \widetilde I_1=q(t_0,I_1),\qquad \widetilde u(t,x)=u(t_0+t,x),\\
 \widetilde q(t,y)
 =q\bigl(t_0+t,q(t_0,\cdot)^{-1}(y)\bigr).
 \end{gathered}
\]
Then $\widetilde q_t=\widetilde u(t,\widetilde q)$, and
\[
 \widetilde q(0,y)=y,\qquad
 \widetilde q_y(0,y)=1,\qquad \widetilde q_{yy}(0,y)=0.
\]
By \eqref{eq:mom-transport} and \eqref{eq:core-ABdef}, for $r\in I_1$,
\[
 \begin{aligned}
 \widetilde m_0(q(t_0,r))&=m(t_0,q(t_0,r))>0,\\
 \widetilde A(t,q(t_0,r))&=A(t_0+t,r)\le0,\\
 \widetilde B(t,q(t_0,r))&=B(t_0+t,r)>0.
 \end{aligned}
\]
We omit the tildes and redefine $K_{ab}$ using the restarted initial momentum.
Step~1 and the bounds $M_1,M_2$ remain valid.

By \eqref{eq:mom-AB-relations} and order preservation,
\[
 \begin{gathered}
 u(t,q(t,r))=\frac{A(t,r)-B(t,r)}2<0<m(t,q(t,r))
 \quad(r\in I_1),\\
 u_{xx}(t,x)=(u-m)(t,x)<0\quad(x\in q(t,I_1)).
 \end{gathered}
\]
Hence \eqref{eq:mom-transport} gives
\[
 \frac{q_{aa}(t,a)}{q_a(t,a)}
 =\int_0^t u_{xx}(\tau,q(\tau,a))q_a(\tau,a)\dd\tau<0
 \qquad(t>0,\ a\in I_1).
\]
Thus $q_a(t,\cdot)$ is nonincreasing on $I_1$.

\proofstep{Step 4: A contradiction from the ratio of flow derivatives.}
First apply the ordinary Cauchy--Schwarz inequality on any $[a,b]\subset I_1$.
Using \eqref{eq:mom-local-mass}, \eqref{eq:momentumdef}, and $u<0$, we obtain
\begin{equation}\label{eq:mom-length-lower}
 \begin{aligned}
 K_{ab}&\le L_{ab}(t)\int_{q(t,a)}^{q(t,b)}m(t,y)\dd y\\
 &=L_{ab}(t)\left[\int_{q(t,a)}^{q(t,b)}u(t,y)\dd y
                    +u_x(t,q(t,a))-u_x(t,q(t,b))\right]\\
 &\le L_{ab}(t)\bigl[u_x(t,q(t,a))-u_x(t,q(t,b))\bigr]
 \le2M_1 L_{ab}(t).
 \end{aligned}
\end{equation}
Thus, with the upper bound from \eqref{eq:mom-length-upper},
\[
 0<\underline{L}_{ab}:=\frac{K_{ab}}{2M_1}
 \le L_{ab}(t)\le\overline{L}_{ab}<\infty.
\]
Both bounds are independent of time once the labels have been fixed.

Fix $c<a<b<d$ in $I_1$. Applying \eqref{eq:mom-length-upper}
to the triples $(c,a,b)$ and $(a,b,d)$, respectively, gives
\[
 \overline{L}_{ca}=\log\frac{M_2}{K_{ab}},\qquad
 \overline{L}_{ab}=\log\frac{M_2}{K_{bd}}.
\]
The monotonicity of $q_a(t,\cdot)$ gives
\[
 \begin{aligned}
 (a-c)q_a(t,a)&\le\int_c^a q_r(t,r)\dd r
 =L_{ca}(t)\le\overline{L}_{ca},\\
 (d-b)q_a(t,b)&\ge\int_b^d q_r(t,r)\dd r=L_{bd}(t)
 \ge\underline{L}_{bd}.
 \end{aligned}
\]
Dividing the two inequalities gives the strictly positive uniform lower bound
\begin{equation}\label{eq:mom-ratio-lower}
 \frac{q_a(t,b)}{q_a(t,a)}
 \ge\frac{(a-c)\underline{L}_{bd}}{(d-b)\overline{L}_{ca}}>0.
\end{equation}
On the other hand, $q_{at}=u_x(t,q)q_a$ by \eqref{eq:flowderivative}; together with \eqref{eq:momentumdef}, this gives
\[
 \begin{aligned}
 \frac{\mathrm d}{\mathrm dt}\log\frac{q_a(t,b)}{q_a(t,a)}
 &=\frac{q_{at}(t,b)}{q_a(t,b)}-\frac{q_{at}(t,a)}{q_a(t,a)}\\
 &=u_x(t,q(t,b))-u_x(t,q(t,a))\\
 &=\int_{q(t,a)}^{q(t,b)}u_{xx}(t,y)\dd y
 =\int_{q(t,a)}^{q(t,b)}(u-m)(t,y)\dd y\\
 &\le-\int_{q(t,a)}^{q(t,b)}m(t,y)\dd y
 \le-\frac{K_{ab}}{L_{ab}(t)}\le-\frac{K_{ab}}{\overline{L}_{ab}}.
 \end{aligned}
\]
The penultimate inequality again uses
$K_{ab}\le L_{ab}\int_{q(t,a)}^{q(t,b)}m$.
Integrating from $0$ to $t$ and using $q_a(0,a)=q_a(0,b)=1$ for the restarted flow, we obtain
\[
 \begin{aligned}
 \log\frac{q_a(t,b)}{q_a(t,a)}
 &\le-\frac{K_{ab}}{\overline{L}_{ab}}\,t,\\
 \frac{q_a(t,b)}{q_a(t,a)}
 &\le e^{-K_{ab}t/\overline{L}_{ab}}\longrightarrow0.
 \end{aligned}
\]
This contradicts \eqref{eq:mom-ratio-lower}. Both cases have been excluded, proving the lemma.
\end{proof}

\subsection{Characterization by momentum signs}\label{sec:momentum-characterization}

\begin{proof}[Proof of Theorem~\ref{thm:momentum-iff}]
We retain the notation in \eqref{eq:core-ABdef}.
\proofstep{Step 1: Positivity of $A$ and $B$ at a common time.}
Suppose, to the contrary, that
\[
 T^*=\infty,\qquad a_0<b_0,\qquad m_0(a_0)>0>m_0(b_0).
\]
By continuity, choose bounded open intervals $I_+,I_-$ with
\[
 \begin{gathered}
 a_0\in I_+,\qquad b_0\in I_-,\qquad \sup I_+<\inf I_-,\\
 m_0>0\ \text{on }I_+,\qquad m_0<0\ \text{on }I_-.
 \end{gathered}
\]
Lemma~\ref{lem:mom-exclusion} gives
\[
 \exists\,t_A\ge0,\ \alpha\in I_+:\qquad A(t_A,\alpha)>0.
\]

Set $\widetilde u(t,x)=-u(t,-x)$. Since $p$ is even,
\[
 \begin{gathered}
 \widetilde P(t,x)=P(t,-x),\\
 \widetilde u_t+\widetilde u\widetilde u_x
 =-(u_t+uu_x)(t,-x)=P_x(t,-x)=-\widetilde P_x(t,x).
 \end{gathered}
\]
Thus $\widetilde u$ is also a global solution, with
\[
 \begin{aligned}
 \widetilde q(t,a)&=-q(t,-a),\qquad
 \widetilde m_0(a)=-m_0(-a),\\
 \widetilde A(t,a)
 &=(\widetilde u-\widetilde u_x)(t,\widetilde q(t,a))
 =(-u-u_x)(t,q(t,-a))=B(t,-a).
 \end{aligned}
\]
Applying Lemma~\ref{lem:mom-exclusion} to $\widetilde u$ gives
\[
 \widetilde m_0>0\ \text{on }-I_-
 \quad\Longrightarrow\quad
 \exists\,t_B\ge0,\ \beta\in I_-:\quad B(t_B,\beta)>0.
\]

Let $T=\max\{t_A,t_B\}$. By \eqref{eq:refined-weighted-AB},
\[
 \begin{aligned}
 e^{q(T,\alpha)}A(T,\alpha)
 &\ge e^{q(t_A,\alpha)}A(t_A,\alpha)>0,\\
 e^{-q(T,\beta)}B(T,\beta)
 &\ge e^{-q(t_B,\beta)}B(t_B,\beta)>0.
 \end{aligned}
\]
Together with \eqref{eq:mom-global-bounds} and \eqref{eq:mom-AB-relations},
these inequalities give
\[
 \begin{aligned}
 B(T,\alpha)&\le0,\qquad A(T,\beta)\le0,\\
 u(T,q(T,\alpha))&=\frac{A(T,\alpha)-B(T,\alpha)}2>0,\\
 u(T,q(T,\beta))&=\frac{A(T,\beta)-B(T,\beta)}2<0.
 \end{aligned}
\]

\proofstep{Step 2: A contradiction from the velocity signs.}
Order preservation in Lemma~\ref{lem:flow} yields
\[
 x_L:=q(T,\alpha)<q(T,\beta)=:x_R,\qquad
 u(T,x_L)>0>u(T,x_R).
\]
By the first-zero argument in Step~1 of Section~\ref{sec:negative-gap},
\[
 \begin{gathered}
 u_x(T,\cdot)\ge-|u(T,\cdot)|,\qquad u(T,x_L)>0\\
 \Longrightarrow\quad
 u(T,x)\ge e^{x_L-x}u(T,x_L)>0\qquad(x\ge x_L).
 \end{gathered}
\]
Taking $x=x_R$ gives a contradiction. Therefore $T^*<\infty$.

\proofstep{Step 3: The converse implication.}
Conversely, if no such pair $a<b$ exists, then $m_0$ has one sign
or satisfies \eqref{eq:global-sign} for some $b\in\R$.
Constantin proved global existence for these configurations for
$H^3$ data \cite[Theorems~4.1 and~4.4]{Constantin2000}.
The same proof applies to $H^s$ data with $s>5/2$, yielding $T^*=\infty$.
The wave-breaking assertion also follows from Lemma~\ref{lem:local}.
\end{proof}

\subsection{Complete classification of the slowly decaying initial data}\label{sec:slow-classification}

For the family \eqref{eq:slow-initial}, extended to $\ell>0$, Theorem~\ref{thm:momentum-iff} gives
\begin{equation}\label{eq:slow-complete-classification}
 T^*<\infty\ \Longleftrightarrow\ 0<\ell<\frac1{\sqrt3},
 \qquad
 T^*=\infty\ \Longleftrightarrow\ \ell\geq\frac1{\sqrt3}.
\end{equation}

\subsection{An \texorpdfstring{$H^2$}{H2} example for the weighted criterion}\label{sec:H2-examples}

We construct an $H^2$ initial profile satisfying Theorem~\ref{thm:refined-window}, although the strict pointwise condition fails everywhere.
This profile does not satisfy the regularity hypothesis of Theorem~\ref{thm:momentum-iff}.
Derivatives are understood in the distributional sense and agree with the classical derivatives away from the origin.

\begin{remark}[An $H^2$ example]\label{rem:H2-piecewise}
Let
\begin{equation}\label{eq:H2-piecewise-data}
 u_0(x)=
 \begin{cases}
 (1+8x^2)^{-1/2},&x<0,\\[1mm]
 (1+4x^2)^{-1/2},&x\geq0.
 \end{cases}
\end{equation}
Then
\begin{equation}\label{eq:H2-piecewise-class}
 u_0\in H^2(\R)\setminus H^{5/2}(\R),\qquad
 m_0=u_0-u_0''\in L^2(\R)\setminus L^1(\R).
\end{equation}
Although $u_0'+|u_0|\geq0$ everywhere, the hypotheses of
Theorem~\ref{thm:refined-window} hold at $x_0=1/2$.
Consequently, the corresponding maximal $H^2$ strong solution undergoes
finite-time wave breaking in the sense of \eqref{eq:breaking}.
\end{remark}

\begin{proof}
\proofstep{Step 1: Second-order regularity and the obstruction to higher regularity.}
For $c>0$, direct differentiation gives
\begin{equation}\label{eq:H2-power-derivatives}
 \begin{aligned}
 \partial_x(1+cx^2)^{-1/2}
 &=-\frac{cx}{(1+cx^2)^{3/2}},\\
 \partial_x^2(1+cx^2)^{-1/2}
 &=\frac{c(2cx^2-1)}{(1+cx^2)^{5/2}}.
 \end{aligned}
\end{equation}
Hence
\begin{equation}\label{eq:H2-piecewise-traces}
 \begin{gathered}
 u_0(0-)=u_0(0+)=1,\qquad u_0'(0-)=u_0'(0+)=0,\\
 u_0''(0-)=-8,\qquad u_0''(0+)=-4.
 \end{gathered}
\end{equation}
For any $\varphi\in C_c^\infty(\R)$, integration by parts on each side of the junction
yields
\[
 \int_\R u_0\varphi''\dd x
 =\int_{-\infty}^0u_0''\varphi\dd x+\int_0^\infty u_0''\varphi\dd x,
\]
because the matching traces of the function and its first derivative cancel the boundary terms at the junction.
Thus the weak second derivative is given by the classical second derivatives on the two half-lines, with no singular term supported at the junction.
It is bounded on each side near the junction. Moreover,
\[
 u_0^{(j)}(x)=O(|x|^{-1-j})\qquad(|x|\to\infty),\qquad j=0,1,2.
\]
Therefore $u_0,u_0',u_0''\in L^2$, and hence $u_0\in H^2$.

To examine higher regularity, let $v\in L^2(\R)$ and $0<\sigma<1$.
Plancherel's identity and Tonelli's theorem give
\begin{equation}\label{eq:H2-fractional-test}
 \begin{aligned}
 \int_\R\int_\R\frac{|v(x+h)-v(x)|^2}{|h|^{1+2\sigma}}\dd x\dd h
 &=c_\sigma\int_\R|\xi|^{2\sigma}|\widehat v(\xi)|^2\dd\xi,\\
 c_\sigma&=\int_\R\frac{|e^{iz}-1|^2}{|z|^{1+2\sigma}}\dd z\in(0,\infty).
 \end{aligned}
\end{equation}
Here the Fourier transform is taken with the unitary normalization.
Thus the left-hand side is finite if and only if $v\in H^\sigma$.
By \eqref{eq:H2-piecewise-traces}, we may choose $\delta>0$ such that
$|u_0''(-r)-u_0''(y)|\geq2$ whenever $0<r,y<\delta$.
It follows that
\begin{equation}\label{eq:H2-jump-obstruction}
 \int_{-\delta}^0\int_0^\delta
 \frac{|u_0''(x)-u_0''(y)|^2}{|x-y|^2}\dd y\dd x
 \geq4\int_0^\delta\int_0^\delta\frac{\dd y\dd r}{(r+y)^2}=\infty.
\end{equation}
Hence $u_0''\notin H^{1/2}$, and consequently $u_0\notin H^{5/2}$.

\proofstep{Step 2: Verification of the pointwise and weighted conditions.}
Since $u_0>0$,
\begin{equation}\label{eq:H2-piecewise-old}
 u_0'(x)+|u_0(x)|=
 \begin{cases}
 \dfrac{1+8x^2-8x}{(1+8x^2)^{3/2}}>0,&x<0,\\[3mm]
 \dfrac{(2x-1)^2}{(1+4x^2)^{3/2}}\geq0,&x\geq0.
 \end{cases}
\end{equation}
On $[0,\infty)$, this profile agrees with $u_{0,1/2}$ in
\eqref{eq:slow-initial}. Hence \eqref{eq:slow-critical} and
\eqref{eq:slow-remainder} give $A(0)=\sqrt2$, $B(0)=0$, and $R_+(0)>0$
at $x_0=1/2$. Since $R_-(0)\ge0$, Theorem~\ref{thm:refined-window}
gives finite-time wave breaking, and Theorem~\ref{thm:restart} gives
entry into the strict pointwise criterion at some earlier time.

\proofstep{Step 3: Nonintegrability of the momentum.}
For $x>0$,
\begin{equation}\label{eq:H2-common-momentum}
 m_0(x)=\frac{(4x^2-1)(4x^2-5)}{(1+4x^2)^{5/2}},\qquad
 \lim_{x\to+\infty}x\,m_0(x)=\frac12.
\end{equation}
Thus $m_0(x)\geq1/(4x)$ for all sufficiently large $x$, so $m_0\notin L^1$.
The inclusion $m_0\in L^2$ follows directly from $u_0\in H^2$.
\end{proof}

\medskip
\noindent\textbf{Comparison of the two criteria.}
Although the initial momentum is positive at a point to the left of a point where it is negative, Theorem~\ref{thm:momentum-iff} does not apply because $u_0\notin H^{5/2}(\R)$.
Theorem~\ref{thm:refined-window}, however, applies with $s=2$ and proves finite-time wave breaking.

\medskip
\noindent\textbf{Acknowledgments.}
Zhaoyang Yin was partially supported by the National Natural Science Foundation of China (Grant No.~12571261).
Weikui Ye was supported by the National Natural Science Foundation of China (Grant No.~12401277).

\medskip
\noindent\textbf{Conflict of interest.}
The authors declare that they have no conflict of interest.

\medskip
\noindent\textbf{Data availability statement.}
The numerical data and source code underlying Tables~\ref{tab:classic-observe}--\ref{tab:negative-core-parameters} are available from the authors upon reasonable request.

\end{document}